\documentclass[11pt]{article}
\usepackage{amsmath,amssymb,amsthm}
\usepackage[T1]{fontenc}
\usepackage{lmodern}
\usepackage[expansion=false]{microtype}
\usepackage{needspace}
\usepackage{xcolor}
\usepackage[hidelinks]{hyperref}

\allowdisplaybreaks
\newtheorem{theorem}{Theorem}[section]
\newtheorem{lemma}[theorem]{Lemma}
\newtheorem{corollary}[theorem]{Corollary}
\newtheorem{proposition}[theorem]{Proposition}
\theoremstyle{definition}
\newtheorem{definition}[theorem]{Definition}
\newtheorem{example}[theorem]{Example}

\theoremstyle{remark}
\newtheorem{remark}[theorem]{Remark}
\numberwithin{equation}{section}
\newcommand{\R}{\mathbb R}
\newcommand{\rad}{\mathcal R_{n-k}}
\newcommand{\Ia}{\mathcal I_k}
\newcommand{\Ifin}{\mathcal I_k^{\mathrm{fin}}}
\newcommand{\D}{C_c^\infty(\R^n)}
\newcommand{\ind}{\mathbf 1}
\DeclareMathOperator{\supp}{supp}

\title{Intersection functions and comparison problems for lower-dimensional Radon transforms}

\author{Michael Roysdon and Artem Zvavitch \ \footnote{Funding: M.R. is supported in
part by the U.S. National Science Foundation under Grant DMS-2702493 (formerly classified as Grant DMS-2548742).A.Z. was supported in part by the
U.S. National Science Foundation under Grants DMS-2247771 and DMS-2604412.  Primary: 52A20, 44A12; Secondary: 42B10, 46F12.
}	
	}

\begin{document}

\maketitle

\begin{abstract}
	We give a unified treatment of $L^p$ comparison problems for the
	Euclidean Radon transform over all $(n-k)$-dimensional planes in
	$\mathbb R^n$ and for the corresponding spherical Radon transform:
	If $\varphi$ and $\psi$ are nonnegative even $L^p$-functions and
	$\varphi$ has the smaller Radon transform, when can we conclude that
	$\|\varphi\|_p\le\|\psi\|_p$?
	
	In the Euclidean case, we introduce the class of generalized
	$k$-intersection functions, extending the definition for hyperplanes.
	We prove that for $p>1$ the comparison holds whenever
	$\varphi^{p-1}$ belongs to this class. A nonzero
	$\varphi\in L^p(\mathbb R^n)$ can satisfy this condition exactly
	in the range $1<p<n/(n-k)$. We characterize these weights by their
	nonnegative pairing with even test functions whose Radon transform is
	nonnegative, and by their representation as dual Radon transforms of
	positive locally finite measures on the space of planes. For homogeneous
	functions of degree $-k$, this representation recovers the classical
	description of generalized $k$-intersection bodies. For log-concave functions we also obtain a reverse form of the endpoint estimate
for the $(n-k)$-dimensional Radon transform, proved by Christ in
general and by Oberlin and Stein in the hyperplane case.
\end{abstract}

\section{Introduction}\label{s:intro}

The relation between the volume of a convex body and the
volumes of its sections has a long history in geometric
tomography. Two classical questions in this direction are
the Busemann--Petty problem and the slicing problem of
Bourgain. Both have simple geometric formulations, but their
solutions required many years of work and led to the
development of several new methods bridging convex geometry, harmonic analysis and probability. 

The Busemann--Petty problem \cite[Problem~1]{BP} asks whether
inequalities between the volumes of central hyperplane
sections of two origin-symmetric convex bodies imply the
same inequality between their volumes. The answer is rather
surprising: it is affirmative in dimensions $n\le4$ and
negative in dimensions $n\ge5$.
The solution was obtained through a long series of
contributions, and a unified analytic proof was given by
Gardner, Koldobsky and Schlumprecht \cite{GKS}.
We refer to the books of Gardner \cite{Gardner} and
Koldobsky \cite{KoldBook} for the history of the problem
and the methods developed in its study.

Zhang \cite{Zhang} considered the lower-dimensional
Busemann--Petty problem, in which hyperplanes are replaced
by $(n-k)$-dimensional linear subspaces.
For one-dimensional sections the answer is affirmative by set inclusion.
For sections of dimension at least four, Bourgain and Zhang \cite{BZ}
gave counterexamples, with a correction by Rubin and Zhang \cite{RZ}. Koldobsky \cite{Kold00} proposed a Fourier-analytic approach to
this problem based on the relation between two classes of intersection
bodies. Lin, Liu and Xiong \cite{LLX} recently settled the remaining
cases of two- and three-dimensional sections in the affirmative.

The slicing problem of Bourgain \cite{Bourgain0} asks for a quantitative
relation between the volume of a convex body and the
volume of one of its sections. More precisely, it asks
whether every origin-symmetric convex body of volume one
in $\R^n$ has a central hyperplane section whose
$(n-1)$-dimensional volume is bounded below by a positive
absolute constant. After several decades of work, this
problem was solved in the affirmative by Klartag and
Lehec \cite{KL}, using a bound of Guan \cite{Guan}.

These problems suggest a functional question. We replace section volumes by
integrals of functions over affine subspaces  and ask when
inequalities between these integrals imply inequalities
between the norms of the functions being integrated.

Throughout the paper $1\le k\le n-1$ and $n \geq 2$. The
$(n-k)$-dimensional  Radon transform is
\[
\rad\varphi(H,t)=\int_{H+t}\varphi(x)dx,
\qquad H\in G_{n-k,n},\quad t\in H^\perp,
\]
where $G_{n-k,n}$ is the Grassmannian of
$(n-k)$-dimensional linear subspaces of $\R^n$ and $H^\perp =\{ x \in \R^n \colon \langle y,x \rangle = 0 \text{ for all } y \in H \}$.
Under what assumptions on even nonnegative functions
$\varphi,\psi\in L^p(\R^n)$, $1\le p<\infty$, does the implication
\begin{equation}\label{e:comparisonproblem}
\rad\varphi\le\rad\psi
\quad\Longrightarrow\quad
\|\varphi\|_p\le\|\psi\|_p
\end{equation}
hold?
The inequality between the transforms is understood almost everywhere with respect to the usual measure on the affine Grassmannian.  
The case $p=1$ follows from Fubini's theorem:
for every nonnegative $u\in L^1(\R^n)$ and every fixed
$H\in G_{n-k,n}$,
\[
\int_{\R^n}u(x)dx
=\int_{H^\perp}\int_Hu(y+t)dydt
=\int_{H^\perp}\rad u(H,t)dt.
\]
For every $p>1$, however, the implication
\eqref{e:comparisonproblem} fails in general, even for strictly
positive even Schwartz functions; see
Theorem~\ref{t:perturbation}. 

The class giving an affirmative answer to
\eqref{e:comparisonproblem} is suggested by the role of
intersection bodies in geometric tomography.
Lutwak introduced intersection bodies in \cite{Lutwak}.
The functional analytic characterization of Goodey, Lutwak and
Weil \cite{GLW} and the Fourier-analytic approach of Koldobsky
\cite{Kold98,Kold00} provide ways to study this class and its
connection with the Busemann--Petty problem.
Zhang's generalized $k$-intersection bodies play the corresponding role in the
lower-dimensional Busemann--Petty problem \cite{Zhang};
see also \cite{RZ,Milman}.

In the present affine setting, the corresponding condition is
imposed on the function $\varphi^{p-1}$. We say that a
nonnegative even locally integrable function $f$ is a
{\it generalized $k$-intersection function }  if
\[
\int_{\R^n}f(x)u(x)dx
=\int_{\mathcal G_{n-k,n}}\rad u(H,t)d\mu(H,t)
\qquad\mbox{for every even }u\in C_c^\infty(\R^n),
\]
for some positive locally finite Radon measure $\mu$ on
$\mathcal G_{n-k,n}$, the space of affine
$(n-k)$-dimensional planes, with $\mu$ invariant under
$(H,t)\mapsto(H,-t)$. We denote this class by $\Ia$.
This definition extends the case of hyperplanes in \cite{KRZcorr} to planes of codimension $k$.
It is an affine, noncompact extension of the functional analytic
constructions associated with intersection bodies.

By Theorem~\ref{t:duality}, an even locally integrable function $f$
belongs to $\Ia$ if and only if $\int_{\R^n}fu\ge0$ for every even
$u\in\D$ satisfying $\rad u\ge 0$.
This is consistent with
Koldobsky's definition of functions positively associated
with an integral transform \cite[Definition~1]{Kold25};
see also \cite[Section~3.8]{GK}.

Theorem~\ref{t:comparison} shows that if $1<p<\infty$,
$\varphi^{p-1}\in\Ia$ and
$\rad\varphi\le\rad\psi$ almost everywhere, then
$\|\varphi\|_p\le\|\psi\|_p$, with equality only when
$\varphi=\psi$ almost everywhere.
 Conversely, if we fix $\varphi$ and ask that
\eqref{e:comparisonproblem} hold for every even nonnegative
$\psi\in L^p(\R^n)$, then the condition $\varphi^{p-1}\in\Ia$
is necessary as well. We present s short discussion  following the proof
of Theorem~\ref{t:comparison}.
By Theorem~\ref{t:obstruction} and Example~\ref{ex:basic}, a nonzero
$\varphi\in L^p(\R^n)$ can satisfy this condition for $p>1$ precisely
when $1<p<n/(n-k)$.

For a nonzero even nonnegative $\varphi\in L^p(\R^n)$,
$1<p<\infty$, with conjugate exponent $p'$, we consider the outer norm quotient
\begin{equation}\label{e:outerquotient}
D_p(\varphi)=\inf\left\{
\frac{\|f\|_{p'}}{\|\varphi\|_p^{p-1}}
\colon
f\in\Ia\cap L^{p'}(\R^n),\
f\ge\varphi^{p-1}\text{ a.e.}
\right\}.
\end{equation}
We take the infimum to be $+\infty$ if no such majorant exists. 
This definition is motivated by the outer volume ratio
distance from a star body to the class of generalized
$k$-intersection bodies; see \cite{GK,GKZ} and the references
therein. Equation~\eqref{e:geometricquotient} gives the
corresponding spherical form of the  quotient.
If $D_p(\varphi)<\infty$, Theorem~\ref{t:comparison} asserts that
\[
\rad\varphi\le\rad\psi
\quad\Longrightarrow\quad
\|\varphi\|_p\le D_p(\varphi)\|\psi\|_p.
\]

Related geometric slicing inequalities involving the outer
volume ratio distance were considered in
\cite{Kold2,Kold3,Kold4,GKZ}. Lower-bound constructions for
geometric slicing inequalities are due to Klartag and Koldobsky \cite{KKold} and Klartag and
Livshyts \cite{KLiv}; see also \cite{KZSharp}.

We also consider reverse norm estimates for the affine Radon
transform. Christ proved in \cite{Christ}  that
\[
\|\rad u\|_{n+1}\le C_{n,k}\|u\|_{p_0},
\qquad p_0=\frac{n+1}{n-k+1}.
\]
For $k=1$ this estimate is due to Oberlin and Stein
\cite{OS}. For nonzero even nonnegative upper semicontinuous
log-concave functions $\varphi\in L^{p_0}(\R^n)$, Theorem~\ref{t:reversechrist} gives the reverse inequality with the same exponents,
\[
\|\varphi\|_{p_0}
\le C^{\mathrm{rev}}_{n,k}\|\rad\varphi\|_{n+1},
\qquad
C^{\mathrm{rev}}_{n,k}
=\frac{2^{1/p_0}e^{n/p_0}n^{n/(2p_0)}}{b_{n,k}},
\]
where $b_{n,k}$ is defined in
\eqref{e:ellipsoidlimiting}.
 Remark~\ref{r:functionaljohn} gives the reverse inequality  for the case of  log-concave functions.
 Related Sobolev stability estimates for
compactly supported functions are given by Terzioglu
\cite[Theorem~4.1]{Terzioglu}.
Further slicing consequences of the positive representation
are collected in Corollary~\ref{p:slicing}.

Theorem~\ref{t:homogeneous} shows that, for a symmetric star body $K$,
$\|\cdot\|_K^{-k}\in\Ia$ if and only if $K\in\mathcal{BP}_k^n$,
where $\mathcal{BP}_k^n$ denotes Zhang's class of generalized
$k$-intersection bodies in $\R^n$. We also recall the known geometric slicing inequality
\cite{GKZ} and give its proof.
Theorem~\ref{t:bpfromaffine} obtains the classical
 Busemann--Petty implication for $K\in\mathcal{BP}_k^n$ by passing to the limit in affine section comparisons on the support of the representing measure.

Section~\ref{s:background} collects the notation and classical
facts used in the proofs.
Sections~\ref{s:definition}--\ref{s:examples} investigate
the class $\Ia$ and its basic properties.
Section~\ref{s:comparison} gives the comparison, reverse norm
and counterexample results.
 In Section~\ref{s:bodies} we discuss homogeneous functions,
generalized intersection bodies, geometric slicing and the
Busemann--Petty problem.

\section{Background}\label{s:background}

\subsection{Radon transforms}

Let $G_{n-k,n}$ denote the Grassmannian of $(n-k)$-dimensional linear
subspaces of $\R^n$, with its rotation-invariant probability
measure $\nu_{n-k}$. We write $P_H$ for orthogonal projection
onto $H$.  The affine Grassmannian is
\[
\mathcal G_{n-k,n}=\{(H,t):H\in G_{n-k,n},\ t\in H^\perp\},
\]
where $(H,t)$ represents $H+t$. Its usual measure is
$d\nu_{n-k}(H)dt$, with $dt$ being the $k$-dimensional Lebesgue measure on $H^\perp$. These spaces are unoriented. Fix $H_0\in G_{n-k,n}$.  Given any plane $(H,t)\in\mathcal{G}_{n-k,n}$, there are $Q\in O(n)$ and $s\in H_0^\perp$ for which $H=QH_0$, $t=Qs$.

Throughout the paper, measurability of sets and functions refers to
the Borel $\sigma$-algebras. Measures on the Grassmannians are
defined on these $\sigma$-algebras.

For a measurable function $u$ on $\R^n$, we define its
$(n-k)$-dimensional Radon transform by
\begin{equation}\label{e:radondefinition}
\rad u(H,t)=\int_{H+t}u(x)dx.
\end{equation}
For a measurable function  $g$ on $\mathcal G_{n-k,n}$, the dual $(n-k)$-dimensional  Radon transform is defined, whenever the integral exists, by 
\[
\rad^*g(x)=\int_{G_{n-k,n}}g(H,P_{H^\perp}x)d\nu_{n-k}(H).
\]
The transforms $\rad$ and $\rad^*$ are related by the formal
duality identity $\langle \rad u,g\rangle=\langle u,\rad^*g\rangle$
(see \cite[Theorem~3.29]{Markoe}).  We use the class of infinitely smooth compactly supported test functions, $\D$, and at times the
usual Schwartz space $\mathcal S(\R^n)$ of rapidly decreasing infinitely smooth test functions. Put
$B_R=\{x:|x|\le R\}$, $B_R(z)=z+B_R$, and let $\kappa_j$
be the volume of the Euclidean unit ball in $\R^j$. Surface
measure on spheres is unnormalized, including counting measure
on $S^0$. We put
\begin{equation}\label{e:cnk}
c_{n,k}=\frac{|S^{n-k-1}|}{|S^{n-1}|}
=\frac{\Gamma(n/2)}{\pi^{k/2}\Gamma((n-k)/2)}.
\end{equation}

We require several classical results, which can be found in  Helgason
\cite[Chapter~I]{Helgason}, \cite{Helgason11}, Markoe
\cite[Chapters~2--3]{Markoe} and Rubin \cite{Rubin}.
Ehrenpreis \cite{Ehrenpreis} gives additional range characterizations.

\begin{lemma}\label{l:classicalradon}
	The $(n-k)$-dimensional Radon transform has the following properties.
	\begin{itemize}
		\item[(i)] It maps $C_c(\R^n)$ into $C_c(\mathcal G_{n-k,n})$ and
		$\D$ into $C_c^\infty(\mathcal G_{n-k,n})$.
		
		\item[(ii)] If $u\colon\R^n\to[0,\infty]$ is measurable, then
		$\rad u\colon\mathcal G_{n-k,n}\to[0,\infty]$ is measurable.
		
		\item[(iii)] It is injective on $\D$.
		
	\end{itemize}
\end{lemma}

\begin{proof} For (i), see \cite[Chapter~II, Propositions~2.2 and~2.5(i)]{Helgason}. Indeed, if $\supp u\subset B_R$, then $\rad u(H,t)=0$ for $|t|>R$.
The set of pairs $(H,t)$ with $|t|\le R$ is a closed subset of the
compact set $G_{n-k,n}\times B_R$.
	Part (iii) follows from the slice-projection theorem
	\cite[Theorem~3.27]{Markoe}.
	We give the proof of (ii).
	For every $(H,t)\in\mathcal G_{n-k,n}$, we have
	\[
	\rad u(H,t)
	=\frac{1}{\kappa_k}\int_{\R^n}
	u(t+P_Hx)\,\ind_{B_1}(P_{H^\perp}x)\,dx.
	\]
	Indeed, writing $x=y+z$ with $y\in H$ and $z\in H^\perp$,
	the integral in $z$ gives the volume $\kappa_k$ of the unit ball
	in $H^\perp$, and the remaining integral is
	$\int_H u(t+y)\,dy$.
	
	Since $P_Hx$ and $P_{H^\perp}x$ depend continuously on $(H,x)$,
	the integrand is a nonnegative measurable function of $(H,t,x)$.
	By Tonelli's theorem \cite[Theorem~8.8(a)]{RudinRC}, its integral
	in $x$ is a measurable function of $(H,t)$.
\end{proof}

The following formula is classical,
\cite[Theorem~3.31]{Markoe}: if $g(H,t)=g_0(|t|)$,  then
\begin{equation}\label{e:radialaverage}
\rad^*g(x)=\frac2{B(k/2,(n-k)/2)}\int_0^1
g_0(|x|s)s^{k-1}(1-s^2)^{\frac{n-k}{2}-1}ds,
\end{equation}
where $B(a,b)=\Gamma(a)\Gamma(b)/\Gamma(a+b)$.
 For $n-k=2$ and $x\not=0$, this becomes
\begin{equation}\label{e:n3average}
\mathcal R_2^*g(x)=\frac k{|x|^k}\int_0^{|x|} g_0(t)t^{k-1}dt.
\end{equation}
For every nonnegative measurable function $u$ on $\R^n$ and every
$x\in\R^n$, Fuglede's identity \cite[\S~5, p.~211]{Fuglede} asserts
\begin{equation}\label{e:normaloperator}
	\rad^*\rad u(x)
	=c_{n,k}\int_{\R^n}u(y)|x-y|^{-k}\,dy,
\end{equation}
with both sides allowed to be infinite
(see also \cite[Theorem~3.54]{Markoe}). We note that, up to a normalization constant, the integral on the right is
the Riesz potential of $u$ of order $n-k$. 
For a signed measurable function $u$, the identity holds at every
$x$ for which the integral on the right converges absolutely. The next lemma is a local form of Solmon's integrability theorem \cite{Solmon}. See also \cite[Theorems~3.33 and~3.35]{Markoe}.

\begin{lemma}\label{l:radonlp}
If $1\le p<n/(n-k)$ and $u\in L^p(\R^n)$, then
$\rad|u|$ is locally integrable for $d\nu_{n-k}(H)dt$.
For every $T>0$,
\begin{equation}\label{e:radonlocalbound}
\int_{|t|\le T}\rad|u|(H,t)d\nu_{n-k}(H)dt
\le C_{n,k,p,T}\|u\|_p.
\end{equation}
\end{lemma}

\begin{proof}
Fix $T>0$ and let $g(H,t)=\ind_{\{|t|\le T\}}$. Observe that duality gives 
\[
\int_{|t|\le T}\rad|u|(H,t)\,d\nu_{n-k}(H)dt
=\int_{\R^n}|u(x)|\,\rad^*g(x)\,dx.
\]
Since $\nu_{n-k}$ is a probability measure, $0\le\rad^*g\le1$.
For $|x|>2T$, the integral in \eqref{e:radialaverage} is over
$0\le s\le T/|x|<1/2$. On this interval the factor
$(1-s^2)^{(n-k)/2-1}$ is bounded, so
$\rad^*g(x)\le C_{n,k}(T/|x|)^k$.
For $1<p<n/(n-k)$ we have $kp'>n$, hence
$\rad^*g\in L^{p'}(\R^n)$ and H\"older's inequality gives
\eqref{e:radonlocalbound}. For $p=1$ the bound follows from $\rad^*g\le1$.
\end{proof}

\subsection{Convex bodies and spherical transforms}

A closed bounded set $K$ in $\R^n$ is called a star body if every straight line passing through the origin crosses the boundary of $K$
at exactly two points different from the origin, the origin is an interior point of $K,$ and the Minkowski functional of $K$ defined by
$\|x\|_K = \min\{a\ge 0:\ x\in aK\}$
is a continuous function on $\R^n.$  We say that $K$ is symmetric if $K=-K$.  We use the polar formula for the volume $|K|$ of a star body $K$:
\[
|K|=\frac{1}{n}\int_{S^{n-1}}\rho_K^n(\theta)d\theta,
\]
where  $\rho_K(\theta)=\|\theta\|_K^{-1}$ is  the radial function of $K$.

The $(n-k)$-dimensional spherical Radon transform of a continuous function $\psi \colon S^{n-1} \to \R$ is defined by 
\[
R_{n-k}\psi(H)=\int_{S^{n-1}\cap H}\psi(\omega)d\omega.
\]
For a finite positive measure $\nu$ on $G_{n-k,n}$ and an integrable
function $\phi$ on $S^{n-1}$, we write $\phi=R_{n-k}^*\nu$ if and only if
\begin{equation}\label{e:sphericalmeasure}
\int_{S^{n-1}}\psi(\theta)\phi(\theta)\,d\theta
=\int_{G_{n-k,n}}R_{n-k}\psi\,d\nu
\end{equation}
for every $\psi\in C(S^{n-1})$.

Zhang's class $\mathcal{BP}_k^n$ consists of the symmetric
star bodies satisfying $\rho_K^k=R_{n-k}^*\nu$ for some
finite positive measure; see \cite{Zhang,Milman,GKZ}.
Lutwak's intersection bodies are the case $k=1$.
For the relation between Zhang's class and Koldobsky's $k$-intersection bodies, see \cite{Milman,Milman2}.
Polar integration gives the identity
\begin{equation}\label{e:bridge}
\rad u(H,0)=R_{n-k}(A_{n-k}u)(H),\qquad
A_{n-k}u(\omega)=\int_0^\infty r^{n-k-1}u(r\omega)dr.
\end{equation}

Following \cite{GKZ}, we define the outer volume ratio distance from
an origin-symmetric star body $K$ to the class $\mathcal{BP}_k^n$ of
generalized $k$-intersection bodies by
\[
d_{\mathrm{ovr}}(K,\mathcal{BP}_k^n)
=\inf 
 \left\{ \left(\frac{|D|}{|K|}\right)^{1/n}\colon K \subset D, D \in  \mathcal{BP}_k^n \right\}.
\]
The polar formula for $|K|$ gives
\begin{equation}\label{e:geometricquotient}
\inf_{\substack{K\subset D\\D\in\mathcal{BP}_k^n}}
\frac{\|\rho_D^k\|_{L^{n/k}(S^{n-1})}}
{\|\rho_K^k\|_{L^{n/k}(S^{n-1})}}
=d_{\mathrm{ovr}}(K,\mathcal{BP}_k^n)^k.
\end{equation}
For a symmetric convex body, John's theorem provides an
ellipsoid $E$ with $E\subset K\subset\sqrt n E$
(see \cite[Chapter~2]{AGM1} or \cite{Gardner}). Ellipsoids belong to $\mathcal{BP}_k^n$, so this distance is at most $\sqrt n$.

A nonnegative function $f$ is $s$-concave if $\{f>0\}$ is convex
and the following condition holds on this set: for $s>0$ the function
$f^s$ is concave, for $s=0$ the function $\log f$ is concave, and
for $s<0$ the function $f^s$ is convex. See also \cite{CW}.

\subsection{Norm estimates and rearrangements}

Let  $p_0=(n+1)/(n-k+1)$ and $q_0=n+1$. The limiting estimate of Christ \cite{Christ} gives
\begin{equation}\label{e:christlimiting}
\|\rad u\|_{q_0}\le C_{n,k}\|u\|_{p_0}.
\end{equation}
See also the earlier work of Drury \cite{Drury}. In fact, Christ's estimate holds with the Lorentz norm
$\|u\|_{L^{p_0,q_0}}$ on the right-hand side of
\eqref{e:christlimiting}, as stated in \cite[Theorem~1.1]{Sato}. The case $k=1$ is due to Oberlin
and Stein \cite{OS}. For any matrix $A\in GL(n)$, 
\begin{equation}\label{e:limitingaffine}
\|\rad(u\circ A)\|_{q_0}
=|\det A|^{-1/p_0}\|\rad u\|_{q_0},\qquad A\in GL(n).
\end{equation}
This affine invariance is discussed in \cite[Section~1]{Drouot}.

By \eqref{e:limitingaffine} and translation invariance of the plane
measure, every ellipsoid $E$ satisfies
\begin{equation}\label{e:ellipsoidlimiting}
\|\rad\ind_E\|_{q_0}=b_{n,k}|E|^{1/p_0},\qquad
b_{n,k}=\frac{\|\rad\ind_{B_1}\|_{q_0}}{\kappa_n^{1/p_0}}>0.
\end{equation}
The constant is explicit from
$\rad\ind_{B_1}(H,t)=\kappa_{n-k}(1-|t|^2)_+^{(n-k)/2}$.

Terzioglu \cite[Theorem~4.1]{Terzioglu} proves two-sided
Sobolev estimates for compactly supported functions.

We also require rearrangements of a function; we follow the conventions in \cite{BennettSharpley}.

For a nonnegative function $f$, write $f^*$ for its decreasing
rearrangement, and observe that 
$\int_Ef\le\int_0^{|E|}f^*(v)dv$. For $0<r<\infty$ and $0<s<\infty$, the Lorentz quasi-norm and its weak counterpart are given by
\[
\|f\|_{L^{r,s}}=
\left(\int_0^\infty[v^{1/r}f^*(v)]^s\frac{dv}{v}\right)^{1/s},
\qquad \|f\|_{r,\infty}=\sup_{v>0}v^{1/r}f^*(v).
\]
We use the next lemma to pass from affine sections to central sections
in the proof of Theorem~\ref{t:bpfromaffine}. After the substitution
$v=\log r$, the estimate of the radial integral uses the argument
in the final value theorem for the Laplace transform
\cite[Section~4.8, Proposition~4.30]{Blower}. For a related limiting
formula for the spherical Radon transform, see Rubin
\cite[Corollary~2.3 and formula~(1.8)]{Rubin2002}.

\begin{lemma}\label{l:limitinglimit}
Let $U\colon\R^n\to[0,\infty)$ be bounded and continuous, and let
$h\colon S^{n-1}\to[0,\infty)$ be continuous. Assume that
\begin{equation}\label{e:uniformlimit}
r^kU(r\omega)\longrightarrow h(\omega),
\quad\mbox{as }r\to\infty,
\end{equation}
uniformly for $\omega \in S^{n-1}$. For $\delta >0$, set $\alpha_\delta = \frac{n+\delta}{k}$ and $\beta_\delta = \frac{n-k+\delta}{k}$.  Then the following statements hold.
\begin{itemize}
    \item[(i)] For each $\delta >0$, $U^{\alpha_\delta} \in L^1(\R^n)$, and 
\begin{equation}\label{e:limitingvolume}
\lim_{\delta\to 0}\delta\int_{\R^n}U(x)^{\alpha_\delta}\,dx
=\int_{S^{n-1}}h(\omega)^{n/k}\,d\omega.
\end{equation}
\item[(ii)] For each $\delta>0$, $\rad(U^{\beta_\delta})(H,t)$ is finite
for every $(H,t)\in\mathcal G_{n-k,n}$. For every $0\le T<\infty$, 
\begin{equation}\label{e:limitingsections}
\lim_{\delta\to 0}\sup_{(H,t)\in G_T}
\left|\delta\rad(U^{\beta_\delta})(H,t)
      -R_{n-k}(h^{(n-k)/k})(H)\right|=0,
\end{equation}
where $G_T = \{(H,t) \in \mathcal{G}_{n-k,n} \colon |t| \leq T\}$. 

\end{itemize}
\end{lemma}

\begin{proof}
To begin, we show  that there is a constant $C>0$ for which 
\begin{equation}\label{e:bound}
U(x)\le C(1+|x|)^{-k}
\end{equation}
holds for every $x\in\R^n$. By \eqref{e:uniformlimit} there exists
$r_0\ge1$ such that
\[
r^kU(r\omega) \leq 1+h(\omega) \leq 1+ \|h\|_\infty
\]
for every $r\ge r_0$ and every $\omega\in S^{n-1}$. Thus
\[
U(r\omega) \leq r^{-k}(1+\|h\|_\infty) \leq \left(1 + \frac{1}{r_0} \right)^k(1+\|h\|_\infty) (1+r)^{-k}.
\]
Set $C_1 =\left(1 + \frac{1}{r_0} \right)^k(1+\|h\|_\infty)$. On $B_{r_0}$ we have 
$$
U(r\omega) \leq \|U\|_\infty (1+r_0)^k (1+r)^{-k}, \quad 0\le r\le r_0, \mbox{ and } \omega \in S^{n-1}.
$$
Set $C_2 = \|U\|_\infty(1+r_0)^k$. Thus, by selecting $C = \max\{C_1,C_2\}$, the claimed estimate \eqref{e:bound} follows. 

We first prove (ii). The argument for (i) is the same, with the
corresponding changes in the dimension and the exponent.

First, fix $\delta>0$. We show that $\mathcal{R}_{n-k} U^{\beta_\delta}$ is finite on $\mathcal{G}_{n-k,n}$. Consider any $(H,t) \in \mathcal{G}_{n-k,n}$. By integrating in the polar coordinates of $H$, using \eqref{e:bound}, and the fact that $t \in H^\perp$, we get
\begin{align*}
\mathcal{R}_{n-k} U^{\beta_\delta}(H,t) &\leq C^{\beta_\delta} \int_H \left(\frac{1}{1+|t+y|}\right)^{k\beta_\delta}dy\\
&= C^{\beta_\delta} \int_H \left(\frac{1}{1+\sqrt{|y|^2+|t|^2}}\right)^{k\beta_\delta}dy\\
&=C^{\beta_\delta}(n-k)\kappa_{n-k} \int_0^\infty \left(\frac{1}{1+\sqrt{r^2+|t|^2}}\right)^{k\beta_\delta}r^{n-k-1}dr\\
&\leq C^{\beta_\delta}(n-k)\kappa_{n-k}\int_0^\infty \left(\frac{1}{1+r}\right)^{n-k+\delta}r^{n-k-1}dr < \infty.
\end{align*}
Indeed, the last integrand is bounded by $r^{n-k-1}$ for $0<r\le1$
and by $r^{-1-\delta}$ for $r\ge1$.

To prove \eqref{e:limitingsections}, fix $0\le T<\infty$.
For $(H,t)\in G_T$, $0<\delta\le1$ and $R\ge1$, put
$$\begin{aligned}
I_1&=\delta\int_{H\cap B_R}U(y+t)^{\beta_\delta}\,dy,
& I_2&=\delta\int_{H\setminus B_R}U(y+t)^{\beta_\delta}\,dy,\\
J_1&=R^{-\delta}\int_{H\cap S^{n-1}}h^{\beta_\delta},
& J_2&=\int_{H\cap S^{n-1}}h^{\beta_\delta}.
\end{aligned}
$$
Since $J_1=R^{-\delta}J_2$, adding and subtracting $J_1$ and $J_2$
and applying the triangle inequality gives
\begin{equation}\label{e:estimate}
\begin{aligned}
 &\left|\delta\rad(U^{\beta_\delta})(H,t)
          -R_{n-k}(h^{(n-k)/k})(H)\right|\\
 &\quad=\left|I_1+(I_2-J_1)+(J_1-J_2)
        +\left(J_2-\int_{H\cap S^{n-1}} h^{(n-k)/k}\right)\right|\\
 &\quad\le I_1+|I_2-J_1|+(1-R^{-\delta})J_2+
        \left|J_2-\int_{H\cap S^{n-1}} h^{(n-k)/k}\right|.
\end{aligned}
\end{equation}

Let $M=\max\{1,C,\|h\|_\infty,\|U\|_\infty\}$, where $C$ is as in
\eqref{e:bound}. For $0<\delta\le1$ we have
$(n-k)/k\le\beta_\delta\le(n-k+1)/k$. Consequently,
\[
 I_1\le\delta\kappa_{n-k}R^{n-k}M^{(n-k+1)/k}.
\]
Since $|H\cap S^{n-1}|=(n-k)\kappa_{n-k}$ for every $H$, the third
and fourth terms on the right of \eqref{e:estimate} are bounded,
respectively, by
\[
\begin{aligned}
 &(n-k)\kappa_{n-k}(1-R^{-\delta})M^{(n-k+1)/k},\\
 &(n-k)\kappa_{n-k}
       \|h^{\beta_\delta}-h^{(n-k)/k}\|_{L^\infty(S^{n-1})}.
\end{aligned}
\]
For fixed $R$ all three bounds tend to zero as $\delta\to 0$,
uniformly in $(H,t)\in G_T$. For the last bound we use the uniform
continuity of $(z,\lambda)\mapsto z^\lambda$ on
$[0,M]\times[(n-k)/k,(n-k+1)/k]$.

It remains to estimate $|I_2-J_1|$. Here we use polar coordinates
in $H$ and the identity
$\delta\int_R^\infty r^{-1-\delta}\,dr=R^{-\delta}$. We get
\begin{align*}
&I_2 - J_1 = \delta\int_{H \setminus B_R}U(y+t)^{\beta_\delta}\,dy - R^{-\delta}\int_{H \cap S^{n-1}}h(\omega)^{\beta_\delta}d\omega\\
&=\delta\int_{H \cap S^{n-1}} \int_R^\infty U(r\omega+t)^{\beta_\delta}r^{n-k-1}drd\omega - \int_{H \cap S^{n-1}} \int_R^\infty h(\omega)^{\beta_\delta}\delta r^{-1-\delta}drd\omega\\
&=\int_{H \cap S^{n-1}} \int_R^\infty\left[(r^kU(r\omega + t))^{\beta_\delta} -h(\omega)^{\beta_\delta} \right] \delta r^{-1-\delta}drd\omega.
\end{align*}
It follows that 
\begin{align*}
|I_2-J_1| &= \left|\int_{H \cap S^{n-1}} \int_R^\infty\left[(r^kU(r\omega + t))^{\beta_\delta} -h(\omega)^{\beta_\delta} \right] \delta r^{-1-\delta}drd\omega\right|\\
&\leq \int_{H \cap S^{n-1}} \int_R^\infty\left|(r^kU(r\omega + t))^{\beta_\delta} -h(\omega)^{\beta_\delta} \right|\delta r^{-1-\delta}dr d\omega\\
&\leq (n-k) \kappa_{n-k} R^{-\delta} e_R(T),
\end{align*}
where
\[
e_R(T)=
\sup_{\substack{r\ge R,\ (H,t)\in G_T\\
 \omega\in H\cap S^{n-1},\ 0<\delta\le1}}
\left|(r^kU(r\omega+t))^{\beta_\delta}-h(\omega)^{\beta_\delta}\right|.
\]
We claim that $e_R(T)\to0$ as $R\to\infty$. We first show that
\begin{equation}\label{e:convergence}
r^kU(t+r\omega) \to h(\omega), \text{ as } r \to \infty,
\end{equation}
uniformly for $(H,t)\in G_T$ and $\omega\in H\cap S^{n-1}$. Put
\[
s=|t+r\omega| = \sqrt{|t|^2 + r^2} \text{ and } \eta = \frac{t+r\omega}{s},
\]
where $r>0$. Since $s\ge r$ and $s-r=|t|^2/(s+r)$, we have
\[
0\le1-\frac{r}{s}\le\frac{T^2}{2r^2},\qquad
|\eta-\omega|\le\frac{|t|}{s}+1-\frac{r}{s}
\le\frac{T}{r}+\frac{T^2}{2r^2}.
\]
Writing $r^kU(t+r\omega)=(r/s)^ks^kU(s\eta)$, we obtain
\[
|r^kU(t+r\omega) - h(\omega)| \leq |s^kU(s\eta) -h(\eta)| + |h(\eta)-h(\omega)| + \left(1- \left(\frac{r}{s}\right)^k\right)\|h\|_\infty, \quad r >0.
\]

The first term tends to zero uniformly by \eqref{e:uniformlimit},
since $s\ge r$. The second tends to zero by the uniform continuity
of $h$, and the last one tends to zero by the estimate for $1-r/s$.
This proves \eqref{e:convergence}. By \eqref{e:bound},
$r^kU(t+r\omega)\le C$, so the uniform continuity of $z^\lambda$
on the rectangle above gives $e_R(T)\to0$ as $R\to\infty$. Thus, complet

\end{proof}

\section{Generalized intersection functions}\label{s:definition}

Reflection about the origin maps $(H,t)$ to $(H,-t)$, so it sends
$(H,t)$ to $(H,-t)$.

\begin{definition}\label{def:genkfun}
An even nonnegative $f\in L^1_{\mathrm{loc}}(\R^n)$ is a
\emph{generalized $k$-intersection function} if there is a positive
locally finite Radon measure $\mu$ on $\mathcal G_{n-k,n}$, invariant
under $(H,t)\mapsto(H,-t)$, such that
\begin{equation}\label{e:definition}
\int_{\R^n}f(x)u(x)\,dx
=\int_{\mathcal G_{n-k,n}}\rad u(H,t)\,d\mu(H,t)
\end{equation}
for every even $u\in\D$. We write $f=\rad^*\mu$ and call $\mu$
a {\it representing measure}. Denote this class by $\Ia$, and the subclass
admitting a finite representing measure by $\Ifin$. For $1<q<\infty$,
put $\Ia^q=\Ia\cap L^q$ and
$\mathcal I_k^{\mathrm{fin},q}=\Ifin\cap L^q$.
\end{definition}

Averaging a representing measure under $t\mapsto-t$ preserves
the identity for even tests, so the symmetry requirement does
not restrict the class.

The dual Radon transform of a positive measure on $\mathcal G_{n-k,n}$
need not be given by a locally integrable function on $\R^n$.  For example, if $\delta_{(H_0,0)}$ denotes
the unit point mass at a fixed central plane, then it satisfies
\[
\int\rad u\,d\delta_{(H_0,0)}=\int_{H_0}u(x)dx.
\]
Its dual is $(n-k)$-dimensional Lebesgue measure on $H_0$, which
is singular with respect to the $n$-dimensional Lebesgue measure.

\begin{lemma}\label{l:Fubini's theorem}
Suppose $f\in\Ia$ is represented by $\mu$. For every nonnegative
measurable function $u$, identity~\eqref{e:definition} holds, with
infinite values allowed. If $\int f|u|<\infty$, it holds for signed
$u$ as well, and $\rad|u|<\infty$ for $\mu$-almost every plane.
\end{lemma}

\begin{proof}
For every measurable set $A\subset\R^n$, Lemma~\ref{l:classicalradon}(ii)
shows that $\rad\ind_A$ is measurable. We define a measure
$\lambda$ on $\R^n$ by
\begin{equation}\label{e:averagedsectionmeasure}
\lambda(A)=\int_{\mathcal G_{n-k,n}}\int_{H+t}\ind_A(x)dx\,d\mu(H,t).
\end{equation}
Countable additivity follows by monotone convergence. For $R>0$, the formula for the volume of a section of the unit ball
following \eqref{e:ellipsoidlimiting}, applied after dilation by $R$, gives
\begin{equation}\label{e:averagedlocalfinite}
\lambda(B_R)=\kappa_{n-k}\int(R^2-|t|^2)_+^{(n-k)/2}d\mu
\le\kappa_{n-k}R^{n-k}\mu\{|t|\le R\}<\infty.
\end{equation}
Here and below $\mu\{|t|\le R\}$ means the measure of all
$(H,t)\in\mathcal G_{n-k,n}$ with $|t|\le R$; this set is compact.
Consequently $\lambda$ is a locally finite Radon measure.

Approximation by simple functions then gives
\begin{equation}\label{e:kernelintegration}
\int u\,d\lambda=\int\rad u\,d\mu
\end{equation}
for every nonnegative measurable function $u$. Both $\lambda$ and $f(x)dx$ are even
and agree on even members of $\D$ by the definition.
Taking even parts shows they agree on all smooth test functions.
Uniform approximation on a fixed compact neighborhood and
uniqueness of Radon measures give $\lambda=f(x)dx$; see
\cite[Theorem~2.14]{RudinRC}. This proves the nonnegative identity.

Apply it to $|u|$ when $\int f|u|<\infty$.
Then $\int\rad|u|d\mu<\infty$, so the plane integrals are absolutely
convergent $\mu$-almost everywhere. Subtracting the identities for
$u_+$ and $u_-$ proves the signed assertion.
\end{proof}

\begin{corollary}\label{c:lpidentity}
Let $1<p<\infty$ and suppose that $\mu$ represents $f\in\Ia^{p'}$.
For every measurable representative of $u\in L^p(\R^n)$,
\[
\int\rad|u|\,d\mu=\int f|u| <\infty,
\]
and \eqref{e:definition} holds for $u$. Any two such representatives $u_1,u_2$ have the same Radon
transform on $\mu$-almost every plane.
\end{corollary}
\begin{proof}
The first assertion follows from Lemma~\ref{l:Fubini's theorem} and
H\"older's inequality. Applying the same lemma to $|u_1-u_2|$ gives
$\int\rad|u_1-u_2|\,d\mu=0$, which proves the last assertion.
\end{proof}
\subsection{Positivity, closure, elementary operations, and approximation}\label{s:positivity}

\begin{theorem}\label{t:duality}
Let $f\in L^1_{\mathrm{loc}}(\R^n)$ be even. Then $f\in\Ia$
if and only if
\begin{equation}\label{e:dualcriterion}
\int fu\ge0\quad\text{for every even }u\in\D
\text{ with }\rad u\ge0.
\end{equation}
\end{theorem}

\begin{proof}
If $f\in\Ia$ and $\mu$ is a positive representing measure of $f$,
then for every even $u\in\D$ with $\rad u\ge0$,
\eqref{e:definition} gives $\int fu=\int\rad u\,d\mu\ge0$.

 Conversely,
nonnegative even test functions first give $f\ge0$ almost everywhere. Set
\[
V=\{\rad u:u\in\D,\ u\text{ even}\}\subset C_c(\mathcal G_{n-k,n}),
\qquad L(\rad u)=\int fu.
\]
Lemma~\ref{l:classicalradon} gives the inclusion and injectivity,
so $L$ is well defined and positive on $V$.

Every $F\in C_c(\mathcal G_{n-k,n})$ has a nonnegative majorant in
$V$. Choose $R$ such that $F(H,t)=0$ for $|t|>R$ and a nonnegative
radial $\chi\in\D$ equal to one on $B_{R+1}$. For $|t|\le R$,
\[
\rad\chi(H,t)\ge\kappa_{n-k}((R+1)^2-R^2)^{(n-k)/2}>0.
\]
A sufficiently large multiple of $\rad\chi$ majorizes $|F|$. Define
\[
P(F)=\inf\{L(v):v\in V,\ v\ge F\}.
\]
The majorization gives a finite upper bound. A majorant $w\in V$ for
$-F$ gives $L(v)\ge-L(w)$ for each $v\ge F$, so the lower bound
is finite as well. It follows that $P$ is sublinear and
$P|_V=L$. The Hahn--Banach theorem in its sublinear form \cite[Theorem~3.2]{RudinFA} extends
$L$ to a linear functional $\widetilde L\le P$ on $C_c$.
For $F\ge0$, $P(-F)\le0$, whence $\widetilde L(F)\ge0$.
The Riesz representation theorem \cite[Theorem~2.14]{RudinRC} gives a positive locally finite Radon measure representing $\widetilde L$. Average this measure under $t\mapsto-t$.
All elements of $V$ are invariant under that reflection, so the
averaging preserves the identity and gives the required symmetry.
\end{proof}

\begin{remark}\label{r:posframework}
Koldobsky \cite[Definition~1]{Kold25} calls a functional
positively associated with a linear operator $T$ if it is nonnegative on every
$u$ with $Tu\ge0$. For $T=\rad$ on even functions in $\D$,
\eqref{e:dualcriterion} is precisely this condition for
$u\mapsto\int fu$. The abstract definition already allows
noncompact spaces. Theorem~\ref{t:duality} supplies its concrete
locally finite representing measure in the present setting.

Spherical variants of our construction are Lutwak's intersection bodies
\cite{Lutwak}, the characterization of Goodey, Lutwak and Weil
\cite{GLW}, and Zhang's class of generalized  $k$-intersection bodies \cite{Zhang}; see also
\cite[Section~3.8]{GK}. In
Theorem~\ref{t:homogeneous} we identify the corresponding homogeneous functions in $\Ia$.

Parhi and Unser \cite{PU} study distributional extensions of the plane
 transform and its dual. For the plane transform of finite positive
measures, see Roysdon \cite{Roysdon} and the work of Terzioglu and
Murray \cite{TM}.
\end{remark}

\begin{corollary}\label{c:closure}
	The class $\Ia$ is a convex cone. If a sequence in $\Ia$ converges
	in the sense of distributions to an even locally integrable function
	$f$, then $f\in\Ia$. In particular, $\Ia$ is closed under
	$L^1_{\mathrm{loc}}$ convergence. Moreover, if $f_j\in\Ia$ for every
	$j$ and $f=\sum_{j=1}^{\infty}f_j$ is locally integrable, then
	$f\in\Ia$. 	For every $q\in(1,\infty)$, the class $\Ia^q$ is norm closed and
	weakly closed in the  subspace of even functions of  $L^q(\R^n)$.
\end{corollary}

\begin{proof}
	By Theorem~\ref{t:duality}, the cone property and the assertion
	about distributional limits follow from \eqref{e:dualcriterion},
	since each inequality is preserved under nonnegative linear
	combinations and passage to the limit. Convergence in
	$L^1_{\mathrm{loc}}$ implies convergence in the sense of distributions.
	
	For the assertion about sums, the partial sums
	$S_N=\sum_{j=1}^N f_j$ belong to $\Ia$ and increase to $f$ almost
	everywhere. Since $f$ is locally integrable, monotone convergence
	gives $S_N\to f$ in $L^1_{\mathrm{loc}}$. Hence $f\in\Ia$.
	
	Finally, for every $u\in\D$, H\"older's inequality gives continuity of
the functional $f\mapsto\int fu$ on $L^q(\R^n)$. Thus each
	inequality in \eqref{e:dualcriterion} defines a weakly closed
	half-space in the even subspace of $L^q(\R^n)$. Their intersection
	is $\Ia^q$, which is therefore both weakly closed and norm closed.
\end{proof}

It can be seen that the class of generalized $k$-intersection functions are closed under the following operations; we leave the proof to the interested reader. 

\begin{proposition}\label{p:operations}
The classes $\Ia$ and $\Ifin$ are closed under finite nonnegative
linear combinations, under the maps $f\mapsto f(A\,\cdot)$ for
$A\in GL(n)$, and under convolution with an even nonnegative
compactly supported function $\rho\in L^1(\R^n)$.

\end{proposition}

The next theorem shows that such weights can be approximated in $L^q$ by dual transforms of smooth, compactly supported densities on $\mathcal G_{n-k,n}$.

\begin{theorem}\label{t:smoothdensity}
Let $1\le q<\infty$ and $f\in\Ia\cap L^q$. There are nonnegative
$g_j\in C_c^\infty(\mathcal G_{n-k,n})$, even in $t$, such that
\begin{equation}\label{e:smoothdensity}
f_j(x)=\int_{G_{n-k,n}}g_j(H,P_{H^\perp}x)d\nu_{n-k}(H),
\qquad\|f_j-f\|_q\longrightarrow0.
\end{equation}
Each $f_j$ is smooth and belongs to $\Ifin\cap L^q$, with
representing measure $g_j(H,t)d\nu_{n-k}(H)dt$.
\end{theorem}

We note that the regularization by rotations and translations used below is
a classical smooth averaging argument; see
\cite[Section~6, Lemmas~6.3--6.4]{vandenBan}.
We give a direct proof, including the truncation of the
representing measure and the $L^q$ convergence.

\begin{proof}
Let $\mu$ be a representing measure of $f$ as in
Definition~\ref{def:genkfun}. For each positive integer $m$, let $\mu_m$
be the restriction of $\mu$ to the set
\[
\{(H,t): H\in G_{n-k,n},\ t\in H^\perp,\ |t|\le m\}.
\]
These pairs represent exactly the planes $H+t$ that meet the closed ball
$B_m$, since $t$ is the point of $H+t$ closest to the origin.
The set of pairs is closed in the compact product $G_{n-k,n}\times B_m$,
since $t\in H^\perp$ means $P_Ht=0$ and $(H,t)\mapsto P_Ht$ is continuous.
It is therefore compact, and the local finiteness of $\mu$ gives
$\mu_m(\mathcal G_{n-k,n})<\infty$, as in \eqref{e:averagedlocalfinite}.
The restriction preserves the symmetry in $t$. As in
\eqref{e:averagedsectionmeasure}, define
a measure $\lambda_m$ on $\R^n$ by
\[
\lambda_m(A)=\int_{\mathcal G_{n-k,n}}\rad\ind_A(H,t)\,d\mu_m(H,t),
\]
where $A\subset\R^n$ is measurable. Since $\mu_m\to \mu$ and
$\rad\ind_A\ge0$, monotone convergence and Lemma~\ref{l:Fubini's theorem}
give
$$
\lambda_m(A)\to \int_{\mathcal G_{n-k,n}}\rad\ind_A\,d\mu
=\int_A f(x)\,dx.
$$
In particular, $0\le\lambda_m\le\lambda_{m+1}\le f(x)\,dx$ as
measures on $\R^n$. The Radon--Nikodym theorem on bounded sets
\cite[Theorem~6.10(b)]{RudinRC} and uniqueness of the densities
on overlaps give $\lambda_m=f_m(x)\,dx$.
We may take $f_m$ even, since reflection sends $H+t$ to $H-t$
and $\mu_m$ is even in $t$. Outside a single null set the densities
satisfy $0\le f_m\le f_{m+1}\le f$. Their limit agrees with $f$,
since its integral over every bounded measurable set $A$ is
$\lim_{m\to\infty}\lambda_m(A)=\int_A f(x)\,dx$. Thus dominated
convergence, with $|f-f_m|^q\le f^q\in L^1(\R^n)$, gives
\begin{equation}\label{e:truncatednorm}
\|f-f_m\|_q\to 0\qquad\text{as }m\to\infty.
\end{equation}
The simple-function argument used to obtain \eqref{e:kernelintegration} gives
$\int f_mu=\int\rad u\,d\mu_m$ for every nonnegative measurable
$u$. For a signed $u\in\D$ we may apply it to $u_+$ and $u_-$,
since $\int f_m|u|\le\int f|u|<\infty$. In particular, $\mu_m$
represents $f_m$.

We now fix $m$ and smooth $\mu_m$ by rotations and translations.
For $\delta>0$, let $\chi_\delta$ be a nonnegative smooth probability
density with respect to Haar probability measure $dQ$ on $O(n)$,
supported in $\|Q-I\|<\delta$. Here
$\|Q-I\|=\sup_{|x|=1}|Qx-x|$ is the Euclidean operator norm.
Let $\rho_\delta\in\D$ be a nonnegative radial probability density
supported in $B_\delta$. The map $x\mapsto Qx+z$ sends $H+t$ to
the plane with direction $QH$ and normal coordinate
$Qt+P_{(QH)^\perp}z$. Averaging the images of $\mu_m$ under these
maps gives a finite positive measure $\mu_{m,\delta}$. For every
nonnegative measurable function $F$ on $\mathcal G_{n-k,n}$,
\begin{equation}\label{e:smoothingrepresenter}
\begin{aligned}
\int F\,d\mu_{m,\delta}
={}&\int_{O(n)}\int_{\R^n}\int_{\mathcal G_{n-k,n}}
F(QH,Qt+P_{(QH)^\perp}z)\\
&\hspace{18mm}d\mu_m(H,t)\rho_\delta(z)\chi_\delta(Q)\,dz\,dQ.
\end{aligned}
\end{equation}

To identify the density of $\mu_{m,\delta}$ it suffices to take
nonnegative $F\in C_c(\mathcal G_{n-k,n})$ in \eqref{e:smoothingrepresenter}.
Fix $H_0\in G_{n-k,n}$. For $w\in H_0^\perp$, put
\[
\beta_\delta(|w|^2)=\int_{H_0}\rho_\delta(y+w)\,dy.
\]
Only $y\in H_0\cap B_\delta$ contributes, so we may differentiate
under the integral with respect to $w$. The integral is radial and
vanishes for $|w|>\delta$. By rotation invariance the same profile
gives the density of $P_{L^\perp}z$ on
every normal space $L^\perp$ when $z$ has density $\rho_\delta$.
In particular, for $v\in L^\perp$, writing $z=y+w$ with $y\in L$
and $w\in L^\perp$ gives
\[
\int_{\R^n}F(L,v+P_{L^\perp}z)\rho_\delta(z)\,dz
=\int_{L^\perp}F(L,s)\beta_\delta(|s-v|^2)\,ds.
\]

Let $K_0=\{Z\in O(n):ZH_0=H_0\}$, with Haar probability measure
$dZ$, and choose $U_H\in O(n)$ with $U_HH_0=H$. To make a smooth
choice near a fixed subspace, apply Gram--Schmidt to linearly independent
projections of fixed basis vectors onto $H$ and $H^\perp$. Taking
the first available choice in a finite cover by such neighborhoods
gives a measurable $U_H$ on $G_{n-k,n}$.

To compute the density at $(L,s)$, write $L=QH_0$ and $s=Qs_0$,
where $s_0\in H_0^\perp$. For fixed $H$, the rotations taking $H$
to $L$ are precisely $QZU_H^{-1}$ with $Z\in K_0$. Write $Q'$ for
the rotation variable in \eqref{e:smoothingrepresenter}. By right
invariance of Haar measure we may apply the quotient integration
formula for $O(n)/K_0$ to $Q'U_H$. This gives integration first in
$Z$ with $dZ$, then in $L$ with $d\nu_{n-k}(L)$
\cite[Theorem~2.51, formula~(2.52)]{Folland}. In the coordinates
of $H_0^\perp$, the rotated offset is $ZU_H^{-1}t$. Substitution
in \eqref{e:smoothingrepresenter} therefore gives
$d\mu_{m,\delta}(L,s)=g_{m,\delta}(L,s)\,d\nu_{n-k}(L)\,ds$, where
\begin{equation}\label{e:smoothingkernel}
\begin{aligned}
g_{m,\delta}(QH_0,Qs_0)
={}&\int_{\mathcal G_{n-k,n}}\int_{K_0}
\chi_\delta(QZU_H^{-1})\\
&\hspace{9mm}\cdot
\beta_\delta(|s_0-ZU_H^{-1}t|^2)\,dZ\,d\mu_m(H,t).
\end{aligned}
\end{equation}
For $Z_0,Z_1\in K_0$, replacing $U_H$ by $U_HZ_1$ amounts to a right
translation in the $Z$ integral. Replacing $(Q,s_0)$ by $(QZ_0,Z_0^{-1}s_0)$ amounts
to a left translation, since $Z_0$ is orthogonal. Thus the formula
is independent of both choices.

Choose $Q$ smoothly near any fixed $L$. Differentiation in $Q$ and
$s_0$ acts only on $\chi_\delta$ and the smooth function
$w\mapsto\beta_\delta(|w|^2)$. On compact coordinate neighborhoods
all these derivatives are uniformly bounded for $|t|\le m$ and
$Z\in K_0$. Since $\mu_m$ is finite, differentiation under the
integral proves that $g_{m,\delta}$ is smooth. Formula~\eqref{e:smoothingkernel}
also gives $g_{m,\delta}\ge0$. Changing $t$ to $-t$ proves evenness
in $s$, and the integrand vanishes for $|s|>m+\delta$. Hence
$g_{m,\delta}$ has compact support.

It remains to prove convergence in $L^q$. Put
$f_{m,\delta}=\rad^*g_{m,\delta}$. By Proposition~\ref{p:ridge},
$\mu_{m,\delta}$ represents $f_{m,\delta}$. For every nonnegative
$u\in\D$, changing variables on the plane gives
\[
\rad u(QH,Qt+P_{(QH)^\perp}z)
=\rad\bigl(u(Q\,\cdot+z)\bigr)(H,t).
\]
Taking $F=\rad u$ in \eqref{e:smoothingrepresenter} and applying
Lemma~\ref{l:Fubini's theorem} to both representing measures, we see
that $\int u f_{m,\delta}$ is the average of
$\int_{\R^n}f_m(y)u(Qy+z)\,dy$ over $Q$ and $z$.
Changing variables $x=Qy+z$ and applying Tonelli's theorem, we obtain
\[
f_{m,\delta}(x)=\int_{O(n)}\int_{\R^n}
f_m(Q^{-1}(x-z))\rho_\delta(z)\chi_\delta(Q)\,dz\,dQ
\]
for almost every $x\in\R^n$. The integral in $z$ is finite for every
$x$ and $Q$, since it is at most
$\|\rho_\delta\|_\infty\int_{B_{|x|+\delta}}f_m$.

For $v\in C_c(\R^n)$, the functions $v(Q^{-1}(\,\cdot-z))$ converge
uniformly to $v$ as $(Q,z)\to(I,0)$. Near $(I,0)$ they are supported
in one fixed ball, so the convergence also holds in $L^q$.
Rotations and translations are isometries of $L^q$, and $C_c(\R^n)$
is dense in $L^q(\R^n)$ for $q<\infty$ \cite[Theorem~3.14]{RudinRC}.
Thus the same $L^q$ convergence holds for $v=f_m$.
Minkowski's integral inequality and the supports of the two probability
densities now give
\[
\|f_{m,\delta}-f_m\|_q
\le\sup_{\substack{\|Q-I\|<\delta\\ |z|\le\delta}}
\|f_m(Q^{-1}(\,\cdot-z))-f_m\|_q
\longrightarrow0\qquad\text{as }\delta\to 0.
\]
For each $m$, choose $\delta_m\in(0,1/m)$ so that
$\|f_{m,\delta_m}-f_m\|_q<1/m$. By \eqref{e:truncatednorm},
\[
\|f_{m,\delta_m}-f\|_q
\le \frac1m+\|f_m-f\|_q\to0
\qquad\text{as }m\to\infty.
\]
The functions $f_{m,\delta_m}=\rad^*g_{m,\delta_m}$ give the required
approximation. Each belongs to $\Ifin$ by Proposition~\ref{p:ridge}
and is smooth by differentiation
in \eqref{e:smoothdensity} under the integral over the compact
Grassmannian. This proves the theorem.
\end{proof}

\section{Examples, families, and nonexamples}\label{s:examples}

We begin with a lemma. 
\begin{lemma}\label{l:ballmass}
Let $f\in\Ia$ be represented by $\mu$. For each $z\in\R^n$, the function
\[
M_{f,z}(R)=R^{-(n-k)}\int_{B_R(z)}f
\]
is nondecreasing in $R>0$, and
\begin{equation}\label{e:massformula}
\lim_{R\to\infty}M_{f,z}(R)=\kappa_{n-k}\mu(\mathcal G_{n-k,n})
\quad\text{in }[0,\infty].
\end{equation}
Thus $f\in\Ifin$ if and only if $\sup_R M_{f,0}(R)<\infty$.
\end{lemma}

\begin{proof}
Lemma~\ref{l:Fubini's theorem} and the formula for the volume of an affine plane section of a ball give
\begin{equation}\label{e:ballidentity}
M_{f,z}(R)=\kappa_{n-k}\int
\left(1-\frac{|P_{H^\perp}z-t|^2}{R^2}\right)_+^{(n-k)/2}d\mu(H,t).
\end{equation}
The integrand increases to one. Apply monotone convergence.
\end{proof}

\begin{proposition}\label{p:offsetgrowth}
If $f\in\Ia\cap L^q$, $1\le q<\infty$, then every representing
measure satisfies
\begin{equation}\label{e:lqoffsetgrowth}
\mu\{|t|\le R\}\le C_{n,k,q}\|f\|_q R^{k-n/q}=o(R^k)
\quad(R\to\infty).
\end{equation}
\end{proposition}

\begin{proof}
In \eqref{e:ballidentity} at radius $2R$ and center zero the
integrand is at least $(3/4)^{(n-k)/2}$ when $|t|\le R$. Hence
\[
\mu\{|t|\le R\}\le C_{n,k}R^{-(n-k)}\int_{B_{2R}}f
\le C_{n,k,q}\|f\|_q R^{-(n-k)+n(1-1/q)}.
\]
H\"older's inequality gives the last estimate for $q>1$. For $q=1$ it follows from $\int_{B_{2R}}f\le\|f\|_1$.
\end{proof}

The next theorem shows that for every $q\in[1,n/k]$,
the zero function is the only member of $\Ia$ in $L^q(\R^n)$.
For $q=n/k$, the same conclusion holds for every
Lorentz space $L^{n/k,s}(\R^n)$ with $s\in(0,\infty)$.

\begin{theorem}\label{t:obstruction}\label{t:lorentz}\label{c:prange} The following hold:
\begin{itemize}  

\item[(i)] If $f\in\Ia$, with $f \neq 0$, then
\begin{equation}\label{e:obstruction}
f\notin L^q(\R^n)\qquad \text{for }1\le q\le n/k,
\end{equation}
and
\begin{equation}\label{e:lorentzobstruction}
f\notin L^{n/k,s}(\R^n)\qquad \text{for }0<s<\infty.
\end{equation}
\item[(ii)]If $f\in\Ia\cap L^{n/k,\infty}$, every representing measure
is finite and satisfies the sharp bound
\begin{equation}\label{e:weakmass}
\mu(\mathcal G_{n-k,n})\le
\frac{n\kappa_n^{(n-k)/n}}{(n-k)\kappa_{n-k}}
\|f\|_{n/k,\infty}.
\end{equation}
Equality holds for $f(x)=(1+|x|^2)^{-k/2}$.
Consequently, if $p>1$, $0\ne\varphi\ge0$ belongs to $L^p$
and $\varphi^{p-1}\in\Ia$, then
\begin{equation}\label{e:prange}
1<p<\frac n{n-k}.
\end{equation}

\end{itemize}
\end{theorem}

Every exponent in this range occurs in Example~\ref{ex:basic}.
In particular, $\Ia$ contains no nonzero integrable or
compactly supported locally integrable function.

\begin{proof}
For $q<n/k$, H\"older's inequality gives
\[
R^{-(n-k)}\int_{B_R}f
\le\kappa_n^{1-1/q}\|f\|_q R^{k-n/q}\longrightarrow0,
\]
contradicting
Lemma~\ref{l:ballmass}. For  $q=n/k$, put
$A(v)=v^{k/n}f^*(v)$. If $A\in L^s(dv/v)$ with $s<\infty$,
monotonicity of $f^*$ gives
\[
\int_{v/2}^v A(w)^s\frac{dw}{w}
\ge2^{-ks/n}(\log2)A(v)^s.
\]
Hence $A$ is bounded and $A(v)\to0$ as $v\to\infty$.
Given $\varepsilon>0$, choose $V$ with $A(v)\le\varepsilon$
for $v\ge V$. Since $k/n<1$, boundedness of $A$ also gives
local integrability of $f^*$, and
\[
W^{-(n-k)/n}\int_0^W f^*(v)dv
\le W^{-(n-k)/n}\int_0^Vf^*(v)dv+
\frac n{n-k}\varepsilon.
\]
Taking $W=|B_R|=\kappa_nR^n$ and using
$\int_{B_R}f\le\int_0^W f^*(v)\,dv$, we can first let
$R\to\infty$ and then $\varepsilon\to 0$. This contradicts
the positive limit in \eqref{e:massformula}. This proves
\eqref{e:lorentzobstruction}, and also the remaining case
of \eqref{e:obstruction}, since $L^{n/k}=L^{n/k,n/k}$.

If $A(v)\le A_0=\|f\|_{n/k,\infty}$, rearrangement gives
\[
\int_{B_R}f\le\int_0^{\kappa_nR^n}f^*(v)dv
\le\frac n{n-k}A_0(\kappa_nR^n)^{(n-k)/n}.
\]
Divide by $R^{n-k}$ and use \eqref{e:massformula}.
For $f_0(x)=(1+|x|^2)^{-k/2}$,
we have
\[
 f_0^*(v)=\left(1+(v/\kappa_n)^{2/n}\right)^{-k/2},
 \qquad \|f_0\|_{n/k,\infty}=\kappa_n^{k/n}.
\]
Indeed, $v^{k/n}f_0^*(v)$ increases to $\kappa_n^{k/n}$ as
$v\to\infty$. By Example~\ref{ex:basic} and Lemma~\ref{l:ballmass},
every representing measure of $f_0$ has total mass $c_{n,k}^{-1}$.
The identity
$\kappa_{n-k}c_{n,k}^{-1}=n\kappa_n/(n-k)$ proves sharpness.
Finally $\varphi^{p-1}\in L^{p'}$, so
\eqref{e:obstruction} gives \eqref{e:prange}.
\end{proof}

\begin{example}\label{ex:profiles}
Gaussian and Cauchy hyperplane densities already occur in
\cite[Example~4.6(1)--(3)]{KRZ}. For $s\ge0$, put
\[
g_0(s)=e^{-s^2},\qquad g_0(s)=(1+s^2)^{-(k+1)/2},\qquad g_0(s)=e^{-s}.
\]
All three functions are integrable on $\R^k$, so their
representing measures are finite. For each, write $\rad^*g(x)=h(r)$ with
$g(H,t)=g_0(|t|)$ and $r=|x|$ (this can be done because of \eqref{e:radialaverage}). Then $h(r)$ is of order $r^{-k}$
as $r\to\infty$. Indeed, on $0<s<1/2$ the substitution
$v=rs$ in \eqref{e:radialaverage} gives an integral comparable to
$r^{-k}\int_0^{r/2}g_0(v)v^{k-1}dv$. On $1/2\le s\le1$ the integral
is at most a constant times $g_0(r/2)=o(r^{-k})$.
Thus the resulting functions belong to $L^q$ for every $q>n/k$.

\end{example}

The following classical dual Radon construction gives examples of
members of $\Ia$. For continuous densities in the hyperplane case,
see \cite[Proposition~4.2]{KRZ}. See also \cite[Chapter~3]{Markoe}.

\begin{proposition}\label{p:ridge}
Let $\nu$ be a finite positive measure on $G_{n-k,n}$ and let
$\rho \colon \mathcal G_{n-k,n} \to [0,\infty)$ be a measurable  function, even in $t$, such that
\[
\int_{G_{n-k,n}}\int_{\substack{t\in H^\perp\\|t|\le R}}
\rho(H,t)\,dt\,d\nu(H)
\]
is finite for every $R>0$. 
Then
\begin{equation}\label{e:ridge}
f(x)=\int_{G_{n-k,n}}\rho(H,P_{H^\perp}x)\,d\nu(H)
\end{equation}
defines a member of $\Ia$, represented by $\rho(H,t)d\nu(H)dt$.
 If $\int_{G_{n-k,n}}\int_{H^\perp}\rho(H,t)\,dt\,d\nu(H)<\infty$, then $f\in\Ifin$.
\end{proposition}

\begin{example}\label{ex:basic}
In \eqref{e:radialaverage}, take $g_0(s)=(1+s^2)^{-n/2}$ and put $r=|x|$.
The substitutions $t=s^2$ and then $v=(1+r^2)t/(1+r^2t)$ give
\begin{equation}\label{e:basicidentity}
(1+|x|^2)^{-k/2}
=\int_{G_{n-k,n}}(1+|P_{H^\perp}x|^2)^{-n/2}d\nu_{n-k}(H).
\end{equation}
The total mass of this representing measure is
\[
\int_{\R^k}(1+|t|^2)^{-n/2}dt
=\frac{\pi^{k/2}\Gamma((n-k)/2)}{\Gamma(n/2)}=c_{n,k}^{-1}.
\]
Thus $f_0(x)=(1+|x|^2)^{-k/2}\in\Ifin$, and
$f_0\in L^q$ exactly when $q>n/k$. For $p>1$, the associated comparison function
\begin{equation}\label{e:basicf}
\varphi_p(x)=(1+|x|^2)^{-k/[2(p-1)]}
\end{equation}
belongs to $L^p$ exactly when $p<n/(n-k)$. In this range all its affine $(n-k)$-plane integrals
are finite, since $k/(p-1)>n-k$. This proves sharpness in
Theorem~\ref{t:obstruction}.
Note that for $p=p_0=(n+1)/(n-k+1)$ we get
$\varphi_{p_0}(x)=(1+|x|^2)^{-(n-k+1)/2}$, a known extremizer
for \eqref{e:christlimiting}. See Drouot \cite[Section~1]{Drouot}
and the references therein.
\end{example}

\begin{example}\label{ex:potential}
Let $u\ge0$ be even, compactly supported, and in $L^1(\R^n)$.
For the density $\rad u(H,t)$ relative to
$d\nu_{n-k}(H)dt$, its dual Radon transform is
$\rad^*(\rad u)(x)=\int_{G_{n-k,n}}\rad u(H,P_{H^\perp}x)d\nu_{n-k}(H)$.
By Fuglede's identity \eqref{e:normaloperator}, the function below has a positive representation.
Consequently,
\[
f(x)=\int_{\R^n}u(y)|x-y|^{-k}dy\in\Ifin,
\qquad
\mu(\mathcal G_{n-k,n})=c_{n,k}^{-1}\int u.
\]
One representing measure is
$c_{n,k}^{-1}\rad u(H,t)d\nu_{n-k}(H)dt$.
If $u$ is bounded, then $f$ is bounded and satisfies
$f(x)=O(|x|^{-k})$ as $|x|\to\infty$. In particular, $f\in L^q$
for every $q>n/k$.
For $u\in\D$ it is smooth, with derivatives transferred to $u$.
These are the usual Riesz potentials of order $n-k$.
\end{example}

\section{Comparison theorems and counterexamples}\label{s:comparison}

We now return to the comparison problem~\eqref{e:comparisonproblem}
for $p\in(1,\infty)$. The following theorem gives an estimate in
terms of the outer norm quotient $D_p(\varphi)$ defined in
\eqref{e:outerquotient}. The proof is based on the argument in
\cite[Lemma~1 and Corollary~1]{Kold25}. See also
\cite{GLW,Kold2,Kold3,Kold4,GKZ,KRZ,KRZcorr}.
\begin{theorem}\label{t:comparison}\label{p:outerquotient}
Let $\varphi,\psi\ge0$ be even measurable functions in $L^p(\R^n)$,
$p>1$, with $\varphi\ne0$. Then $D_p(\varphi)\ge1$, with
equality if and only if $\varphi^{p-1}\in\Ia$.

If $D_p(\varphi)<\infty$ and
\begin{equation}\label{e:acomparison}
\rad\varphi(H,t)\le\rad\psi(H,t)
\quad\text{for }d\nu_{n-k}(H)dt\text{-almost every }(H,t),
\end{equation}
then
\begin{equation}\label{e:outercomparison}
\|\varphi\|_p\le D_p(\varphi)\|\psi\|_p.
\end{equation}
In particular, $\varphi^{p-1}\in\Ia$ and
$\rad\varphi\le\rad\psi$ imply
$\|\varphi\|_p\le\|\psi\|_p$, with equality only when
$\varphi=\psi$ almost everywhere. If $D_p(\varphi)<\infty$ and $\psi\ne0$, the equivalent ratio form is
\begin{equation}\label{e:outersectionquotient}
\frac{\|\varphi\|_p}{\|\psi\|_p}
\le D_p(\varphi)\operatorname*{ess\,sup}_{(H,t)}
\frac{\rad\varphi(H,t)}{\rad\psi(H,t)}.
\end{equation}
Here $0/0=0$ and a positive numerator divided by zero has
value $+\infty$.
\end{theorem}

\begin{proof}
Every admissible majorant has
$\|f\|_{p'}\ge\|\varphi\|_p^{p-1}$.
Its existence forces $p<n/(n-k)$ by
Theorem~\ref{t:obstruction}, so the ordinary Radon transforms
are locally integrable by Lemma~\ref{l:radonlp}. 
Choose an admissible majorant $f$ in \eqref{e:outerquotient}.

By Theorem~\ref{t:smoothdensity} there are nonnegative
$g_j\in C_c^\infty(\mathcal G_{n-k,n})$ such that
$f_j=\rad^*g_j\to f$ in $L^{p'}(\R^n)$. Integrating
\eqref{e:acomparison} against $g_j(H,t)d\nu_{n-k}(H)dt$ gives
\[
\int f_j\varphi=\int g_j\rad\varphi
\le\int g_j\rad\psi=\int f_j\psi.
\]
All integrals are finite by Corollary~\ref{c:lpidentity} and
H\"older's inequality. Passing to the limit gives
\[
\|\varphi\|_p^p\le\int f\varphi
\le\int f\psi\le\|f\|_{p'}\|\psi\|_p.
\]
Dividing by $\|\varphi\|_p^{p-1}$ and taking the infimum over $f$ gives \eqref{e:outercomparison}.

To obtain \eqref{e:outersectionquotient}, multiply $\psi$ by
the essential supremum in that formula and apply
\eqref{e:outercomparison}. An infinite supremum gives the inequality immediately.
The supremum is positive. Indeed, $\rad\psi$ is finite almost
everywhere, and $\rad\varphi$ is positive on a set of positive plane measure
because Tonelli's theorem gives
\[
\int_{G_{n-k,n}}\int_{H^\perp}\rad\varphi(H,t)\,dt\,d\nu_{n-k}(H)
=\int_{\R^n}\varphi(x)\,dx>0.
\]
If $f=\varphi^{p-1}$,
equality of the norms forces equality in H\"older's inequality.
Thus $\psi$ is a constant multiple of $\varphi$ almost everywhere,
and their equal nonzero norms give $\psi=\varphi$ almost everywhere.

To prove the assertion about $D_p=1$, use
$(a+b)^{p'}\ge a^{p'}+b^{p'}$ for $a,b\ge0$. Thus for every admissible $f$,
\[
\|f-\varphi^{p-1}\|_{p'}^{p'}
\le\|f\|_{p'}^{p'}-\|\varphi\|_p^p.
\]
A minimizing sequence when $D_p=1$ therefore converges to
$\varphi^{p-1}$ in $L^{p'}$. Corollary~\ref{c:closure}
gives membership in $\Ia$. The converse follows by using
that weight itself.
\end{proof}

	\begin{remark}\label{r:GorevKosov}
		Gorev and Kosov \cite{GorevKosov} consider a version of the
		Busemann--Petty problem for log-concave functions. Let $p=n/(n-k)$.
 For even upper semicontinuous log-concave functions $\varphi,\psi$
with positive finite integrals, Theorem~5.7 and Lemma~4.11
of \cite{GorevKosov} give
		\[
		\rad\varphi(H,0)\le\rad\psi(H,0)
		\quad\text{for all }H\in G_{n-k,n}
		\quad\Longrightarrow\quad
		\|\varphi\|_p\le(C L_{\varphi^p})^k\|\psi\|_p,
		\]
		where $C$ is absolute and $L_{\varphi^p}$ is the isotropic constant
		of $\varphi^p$.
 Indeed, we apply \cite[Theorem~5.7]{GorevKosov} with section
dimension $n-k$. The function $\varphi^p$ is centered by evenness.
By \cite[Lemma~4.11]{GorevKosov},
\[
 \|\psi\|_1^{(n-k)/n}\|\psi\|_\infty^{k/n}
 \le e^k\|\psi\|_p,
\]
and we absorb $e$ in the constant $C$.
		
		The comparison in \cite[Theorem~5.7]{GorevKosov} concerns central
		sections of log-concave functions. In  our Theorem~\ref{t:comparison}
		the comparison is between affine sections and $\psi$ need not
		be log-concave, so this theorem does not follow directly from
		\cite[Theorem~5.7]{GorevKosov}. Conversely,
		Theorem~\ref{t:obstruction} gives $\Ia\cap L^{n/k}=\{0\}$, so
		$D_p(\varphi)=\infty$ at $p=n/(n-k)$. Thus our finite-$D_p$
		comparison does not recover the estimate above.

        \end{remark}

\begin{corollary}\label{p:slicing}
Let $1\le p<\infty$ and $\varphi\in L^p(\R^n)$ be nonnegative and measurable. Suppose $f\in\Ia$ satisfies
$f\ge\varphi^{p-1}$ almost everywhere on $\{\varphi>0\}$,
with the right side interpreted as one for $p=1$.
For any positive representing measure $\mu$ of $f$,
\begin{equation}\label{e:positivepairslicing}
\|\varphi\|_p^p\le\int f\varphi
=\int\rad\varphi\,d\mu.
\end{equation}
Let $1\le r\le\infty$ and $1/r+1/r'=1$. If
$0<\mu(\mathcal G_{n-k,n})<\infty$, then
\begin{equation}\label{e:lqmuslicing}
\|\varphi\|_p^p\le
\mu(\mathcal G_{n-k,n})^{1/r'}\|\rad\varphi\|_{L^r(\mu)}.
\end{equation}

If
$d\mu=\rho(H,t)d\nu_{n-k}(H)dt$ with $\rho\in L^{r'}$,
then
\begin{equation}\label{e:outerslicingdensity}
\|\varphi\|_p^p\le\|\rho\|_{r'}\|\rad\varphi\|_r,
\end{equation}
with both sides allowed to be infinite.
\end{corollary}

For log-concave inputs one can reverse Christ's estimate
with exactly its limiting exponents. The following is an
elementary consequence of John's ellipsoid theorem and  \eqref{e:limitingaffine}.

\begin{theorem}\label{t:reversechrist}
Put $p_0=(n+1)/(n-k+1)$, $q_0=n+1$, and let $b_{n,k}$
be as in \eqref{e:ellipsoidlimiting}. If $\varphi\in L^{p_0}(\R^n)$ is a non-zero even nonnegative upper semicontinuous log-concave function, then 
\begin{equation}\label{e:reversechrist}
\|\varphi\|_{p_0}\le C^{\mathrm{rev}}_{n,k}
\|\rad\varphi\|_{q_0},\qquad
C^{\mathrm{rev}}_{n,k}=
\frac{2^{1/p_0}e^{n/p_0}n^{n/(2p_0)}}{b_{n,k}}.
\end{equation}
\end{theorem}

\begin{proof}
First, note that $\varphi$ has a finite positive maximum $M=\varphi(0)$, and
each superlevel set $\{\varphi\ge t\}$, $0<t<M$, is a symmetric convex body. Set $u_0=n/p_0$ and
$K=\{\varphi\ge Me^{-u_0}\}$.
Convexity of $-\log(\varphi/M)$ implies that $\{\varphi>Me^{-u}\}\subset K $ for $0 < u \leq u_0$, and $\{\varphi>Me^{-u}\}\subset (u/u_0)K$ for $u \geq u_0$. 
Hence, using the layer-cake formula, we have
\[
\|\varphi\|_{p_0}^{p_0}
\le M^{p_0}|K|\left(1-e^{-n}
+n^{-n}\int_n^\infty e^{-v}v^n\,dv\right)
\le2M^{p_0}|K|,
\]
where we used $\int_n^\infty e^{-v}v^n\,dv\le n^n$.

Since $K$ is symmetric and convex, we can apply John's theorem to find an ellipsoid $E$ such that $E\subset K\subset\sqrt n E$. Thus, \eqref{e:ellipsoidlimiting} gives
\[
\|\rad\varphi\|_{q_0}\ge
Me^{-n/p_0}\|\rad\ind_E\|_{q_0}
\ge Me^{-n/p_0}b_{n,k}n^{-n/(2p_0)}|K|^{1/p_0}.
\]
Combining both bounds establishes the result.
\end{proof}

	\begin{remark} \label{r:functionaljohn} We can drop the assumption of evenness and improve the constant in Theorem~\ref{t:reversechrist} by using the functional John ellipsoid theorem of
		Alonso-Guti\'errez, Gonz\'alez Merino, Jim\'enez and Villa \cite{FunctionalJohn}.
		For a nonzero nonnegative upper semicontinuous log-concave
		$\varphi\in L^{p_0}(\R^n)$, apply this theorem to
		$\varphi^{p_0}$. The first bound in \cite[(2.6)]{GorevKosov}
		gives an ellipsoid $E$ and $a>0$ with
		$a\ind_E\le\varphi^{p_0}$ and
		\[
		\left(\frac{\|\varphi\|_{p_0}^{p_0}}{a|E|}\right)^{1/n}
		\le
		\frac{e}{\sqrt n}
		\left(\frac{(n+1)^{(n+1)/2}}{\kappa_n}\right)^{1/n}
		\le e\sqrt n.
		\]
For the last inequality we use $\kappa_n\ge(2/\sqrt n)^n$
and $(n+1)^{1+1/n}\le 4n$, since $n+1\le 2n$ and $n+1\le 2^n$.
		Together with \eqref{e:ellipsoidlimiting}, this gives
		\[
		\|\varphi\|_{p_0}
		\le
		\frac{e^{n/p_0}n^{n/(2p_0)}}{b_{n,k}}
		\|\rad\varphi\|_{q_0}.
		\]
		This implies Theorem~\ref{t:reversechrist}, with a smaller
		constant and without the assumption of evenness.
	\end{remark}

We adapt the argument of Koldobsky \cite[Lemma~2]{Kold25} and also
give an explicit example. For the hyperplane case, see
\cite[Theorem~1.9]{KRZ} and \cite{KRZcorr}.

\begin{theorem}\label{t:perturbation}\label{p:gaussiancounter}
Let $1<p<\infty$ and let $\psi\in\mathcal S(\R^n)$ be strictly
positive and even. There exists a strictly positive even
$\varphi\in\mathcal S(\R^n)$ such that
\[
 \rad\varphi(H,t)\le\rad\psi(H,t)
 \quad\text{for every }(H,t)\in\mathcal G_{n-k,n},
 \qquad \|\varphi\|_p>\|\psi\|_p.
\]
An explicit example is obtained by a compactly supported perturbation
of a Gaussian.
\end{theorem}

\begin{proof}
Choose an integer $N>n/(p-1)$. Since $\psi$ is a Schwartz
function,
\[
 0<\psi^{p-1}(x)\le C_N^{p-1}(1+|x|)^{-N(p-1)}.
\]
Thus $\psi^{p-1}\in L^1(\R^n)$, so $\psi^{p-1}\notin\Ia$ by
Theorem~\ref{t:obstruction}(i). By Theorem~\ref{t:duality} there is
an even $u\in\D$ with $\rad u\ge0$ and $\int\psi^{p-1}u<0$.
Since $\psi$ is continuous and strictly positive, we have
$\min_{\supp u}\psi>0$. For
\[
0<\varepsilon<\frac{\min_{\supp u}\psi}{2\|u\|_\infty},
\]
the function $\varphi_\varepsilon=\psi-\varepsilon u$ is strictly
positive and $\rad\varphi_\varepsilon\le\rad\psi$.
H\"older's inequality gives
\[
\|\psi\|_p^{p-1}\|\varphi_\varepsilon\|_p
\ge\int\psi^{p-1}\varphi_\varepsilon
=\|\psi\|_p^p-\varepsilon\int\psi^{p-1}u
>\|\psi\|_p^p.
\]
This proves the strict norm inequality. The perturbation is smooth
and compactly supported, so it preserves smoothness and the Schwartz
class.

For an explicit example take $\psi(x)=e^{-|x|^2}$. Choose a nonzero 
nonnegative radial nonincreasing $\chi\in\D$, supported
in $B_1$, and put
$u_R(x)=R^{-(n-k)}\chi(x/R)-\chi(x)$, $R>1$.
 The function $\rad\chi(H,t)$ is nonincreasing in $|t|$, so
\[
\rad u_R(H,t)=\rad\chi(H,t/R)-\rad\chi(H,t)\ge0.
\]
For $f=e^{-(p-1)|x|^2}$,
$\int fu_R\le R^{-(n-k)}\|\chi\|_\infty\|f\|_1-\int f\chi<0$
provided
\begin{equation}\label{e:explicitR}
R^{n-k}>
\frac{\|\chi\|_\infty(\pi/(p-1))^{n/2}}
{\int e^{-(p-1)|x|^2}\chi(x)dx}.
\end{equation}
Applying H\"older's inequality as above completes the proof for
$0<\varepsilon<e^{-R^2}/(2\|u_R\|_\infty)$.
\end{proof}

Finally, for $p \ge \frac{n}{n-k}$ it is possible to construct a relatively simple counterexample to the problem.

\begin{example}\label{ex:elementary} 
Fix $M>1$. For $p>n/(n-k)$, take $\varphi=\ind_{B_1}$ and
$\psi=M^{-(n-k)}\ind_{B_M}$. By the ball-section formula,
\[
\rad\varphi(H,t)=\kappa_{n-k}(1-|t|^2)_+^{(n-k)/2}
\le \kappa_{n-k}(1-|t|^2/M^2)_+^{(n-k)/2}=\rad\psi(H,t),
\]
while $\|\psi\|_p=M^{n/p-(n-k)}\|\varphi\|_p<\|\varphi\|_p$.

At $p=n/(n-k)$, choose $c>1$ so large that
$c^p-(c-1+M^{-(n-k)})^p>1-M^{-n}$ and put
\[
\varphi=c\ind_{B_1},\qquad
\psi=(c-1)\ind_{B_1}+M^{-(n-k)}\ind_{B_M}.
\]
Such a $c$ exists because the mean value theorem gives
\[
c^p-(c-1+M^{-(n-k)})^p
\ge p(1-M^{-(n-k)})(c-1+M^{-(n-k)})^{p-1}\longrightarrow\infty
\quad\text{as }c\to\infty.
\]
Adding $(c-1)\ind_{B_1}$ to both functions in the preceding
section comparison preserves the inequality. Since $p(n-k)=n$,
\[
\|\psi\|_p^p=\kappa_n\big[(c-1+M^{-(n-k)})^p+1-M^{-n}\big]
<\kappa_n c^p=\|\varphi\|_p^p .
\]

\end{example}

\section{\textcolor{red}Generalized intersection bodies and the Busemann--Petty problem}
\label{s:bodies}

In this section we investigate the connection between the class $\Ia$ and the classical spherical construction appearing in
\cite{Lutwak,GLW,Zhang}. We use the normalization from
Section~\ref{s:background}.

\begin{theorem}\label{t:homogeneous}\label{c:bodies}
Let $\phi\ge0$ be even and continuous on $S^{n-1}$, and put
$f_\phi(x)=|x|^{-k}\phi(x/|x|)$ for $x\ne0$.
Then $f_\phi\in\Ia$ if and only if
$\phi=R_{n-k}^*\nu$ for some finite positive measure $\nu$ on $G_{n-k,n}$.
Every positive affine representing measure of $f_\phi$ is
finite and supported on the central planes $t=0$, with mass
\[
\frac1{(n-k)\kappa_{n-k}}\int_{S^{n-1}}\phi(\omega)d\omega.
\]
In particular, for a symmetric star body $K$,
\begin{equation}\label{e:bodyequivalence}
K\in\mathcal{BP}_k^n
\quad\Longleftrightarrow\quad
\|\cdot\|_K^{-k}\in\Ia
\quad\Longleftrightarrow\quad
\|\cdot\|_K^{-k}\in\Ifin.
\end{equation}

\end{theorem}

\begin{proof}
The density is locally integrable since $k<n$.
If $\phi=R_{n-k}^*\nu$, polar integration and
\eqref{e:bridge} give
\begin{equation}\label{e:centralrepresentation}
\int f_\phi u=\int_{S^{n-1}}\phi A_{n-k}u
=\int_{G_{n-k,n}}\rad u(H,0)d\nu(H).
\end{equation}
Conversely, homogeneity and \eqref{e:ballidentity} give
\[
\frac1{n-k}\int_{S^{n-1}}\phi
=\kappa_{n-k}\int
\left(1-\frac{|t|^2}{R^2}\right)_+^{(n-k)/2}d\mu.
\]
As $R\to\infty$ the integrand increases to one. Thus monotone
convergence gives the stated formula for the total mass of $\mu$.
Since this mass is finite, we can now let $R\to 0$ and use
dominated convergence. The integrand tends to $\ind_{\{t=0\}}$,
so $\mu\{t=0\}=\mu(\mathcal G_{n-k,n})$.
 Write $d\mu(H,t)=d\nu(H)\delta_0(dt)$ and test with
$u(r\omega)=\eta(r)\psi(\omega)$, where
$\eta\in C_c^\infty((1,2))$ and
$\int r^{n-k-1}\eta(r)dr=1$.
For smooth even $\psi$ this gives \eqref{e:sphericalmeasure};
odd parts vanish and uniform approximation extends it to
all continuous $\psi$. Finally take $\phi=\rho_K^k$.
\end{proof}

\subsection{Spherical comparisons and geometric slicing}

The spherical comparison principle follows from \cite[Lemma~1]{Kold25}. Its hyperplane form is given in \cite[Theorem~1.4(a)]{KRZ}.  If $F,G>0$ are even continuous
functions on $S^{n-1}$, $R_{n-k}F\le R_{n-k}G$, and
$F^{p-1}=R_{n-k}^*\nu$ with $\nu\ge0$, then
$\|F\|_p\le\|G\|_p$ for $p>1$.
 Since $R_{n-k}(\rho_K^{n-k})(H)=(n-k)|K\cap H|$,
taking $p=n/(n-k)$ gives the classical Busemann--Petty
implication for $K\in\mathcal{BP}_k^n$
\cite{Zhang,GKZ}. We give an affine limiting proof below.

The following slicing inequality is a special case of \cite[Theorem~1 and Section~5.2]{GKZ}, with $L=B_1$ and $g=1$. It was first obtained by Koldobsky in \cite[Corollary~1]{Kold4}.

\begin{proposition}\label{p:geometricslicing}
For a symmetric star body $K$ and a continuous $h\ge0$ on $K$,
\begin{equation}\label{e:geometricslicing}
\int_Kh\le
\frac{n\kappa_n^{(n-k)/n}}{(n-k)\kappa_{n-k}}
d_{\mathrm{ovr}}(K,\mathcal{BP}_k^n)^k|K|^{k/n}
\sup_{H\in G_{n-k,n}}\int_{K\cap H}h.
\end{equation}
\end{proposition}

\begin{proof}

Inequality~\eqref{e:geometricslicing} also follows by letting
$p\downarrow1$ in Corollary~\ref{p:slicing}. For $h\ne0$ take
$\varphi_p=h^{1/p}\ind_K$ and
$f_p=\|h\|_\infty^{(p-1)/p}\|\cdot\|_D^{-k}$.
Then $f_p\ge\varphi_p^{p-1}$ on $K$, and
$h^{1/p}\to h$ uniformly there. The section volumes are
uniformly bounded, so the section integrals converge
uniformly too. Use the same mass estimate and infimum.
 This argument uses the finite representing measure of the homogeneous majorant for each $p$.

\end{proof}

\subsection{The Busemann--Petty problem}\label{s:bpaffine}

The spherical functional analytic argument already gives the
following classical implication \cite{Zhang,GKZ}.
We show how it also follows as a limit of subcritical
affine positive pairings.

\begin{theorem}\label{t:bpfromaffine}
Let $K,L$ be symmetric star bodies, with
$K\in\mathcal{BP}_k^n$. If
\begin{equation}\label{e:bpcentralassumption}
|K\cap H|\le|L\cap H|\qquad(H\in G_{n-k,n}),
\end{equation}
then $|K|\le|L|$.
\end{theorem}

\begin{proof}
Choose a nonnegative radial $\chi\in\D$, supported in
$B_1$, with integral one, and set
$U_M=\|\cdot\|_M^{-k}*\chi$ for $M=K,L$.
These functions are smooth, bounded and strictly positive.
Uniform continuity of $\rho_M$ gives
\begin{equation}\label{e:bodyregularizedtail}
r^k U_M(r\omega)\longrightarrow\rho_M(\omega)^k
\quad\text{as }r\to\infty,\ \text{uniformly on }S^{n-1}.
\end{equation}
Indeed, the same convergence holds for
$r^k\|r\omega-y\|_M^{-k}$ uniformly in $\omega$ and
$y\in\supp\chi$, and one integrates against $\chi$.
If $\rho_K^k=R_{n-k}^*\nu$, apply \eqref{e:centralrepresentation}
to the function $y\mapsto\chi(x-y)$. This is allowed by
Lemma~\ref{l:Fubini's theorem}, even though the translated function
need not be even. Integrating $\chi(x-y)$ over $y\in H$ gives
$\rad\chi(H,P_{H^\perp}x)$. Thus, by Proposition~\ref{p:ridge},
\begin{equation}\label{e:compactoffsetregularization}
U_K(x)=\int\eta(P_{H^\perp}x)d\nu(H),\qquad
d\mu(H,t)=d\nu(H)\eta(t)dt,
\end{equation}
where $\eta(t)=\rad\chi(H,t)$ is radial, nonnegative,
even, supported in $|t|\le1$, and has integral one in
each normal space. Thus $\mu$ is a fixed finite positive
representation of $U_K$, supported in bounded offsets.

First assume strict section inequalities. Their continuous
gap on compact $G_{n-k,n}$ has a positive minimum.
For $\delta>0$ put
\begin{equation}\label{e:bpsubcriticalfunctions}
p_\delta=\frac{n+\delta}{n-k+\delta},\qquad
\varphi_\delta=U_K^{(n-k+\delta)/k},\qquad
\psi_\delta=U_L^{(n-k+\delta)/k}.
\end{equation}
Then $1<p_\delta<n/(n-k)$,
$\varphi_\delta^{p_\delta-1}=U_K$, and both functions
are in $L^{p_\delta}$ by Lemma~\ref{l:limitinglimit}.
By \eqref{e:limitingsections} with $T=1$ and the identity
$R_{n-k}(\rho_M^{n-k})(H)=(n-k)|M\cap H|$, we have
\[
 \delta\big(\rad\psi_\delta(H,t)-\rad\varphi_\delta(H,t)\big)
 \longrightarrow(n-k)\big(|L\cap H|-|K\cap H|\big)
\]
uniformly for $|t|\le1$ as $\delta\to 0$. Since the limit
has a positive minimum, $\rad\varphi_\delta\le\rad\psi_\delta$
on every plane with $|t|\le1$ for all sufficiently small $\delta$.
By \eqref{e:compactoffsetregularization}, $\mu$ is supported on
these planes. Lemma~\ref{l:Fubini's theorem} and H\"older's
inequality now give
\[
\|\varphi_\delta\|_{p_\delta}^{p_\delta}
=\int\rad\varphi_\delta\,d\mu
\le\int\rad\psi_\delta\,d\mu
=\int U_K\psi_\delta
\le\|\varphi_\delta\|_{p_\delta}^{p_\delta-1}
\|\psi_\delta\|_{p_\delta}.
\]
It follows that
$\int U_K^{(n+\delta)/k}\le\int U_L^{(n+\delta)/k}$.
Multiply by $\delta$ and use \eqref{e:limitingvolume}
to obtain $n|K|\le n|L|$.
For non-strict inequalities apply this to $(1+\varepsilon)L$
and let $\varepsilon\to 0$.
\end{proof}

The full classification needs additional geometric input.
 Lin, Liu and Xiong \cite[Theorem~3.3]{LLX} construct, for every symmetric convex body $K$ in dimension $n\ge4$, 
a finite positive measure on $G_{3,n}$ representing
$\rho_K^{n-3}$ under $R_3^*$. To pass from the probability
measures on the spheres in \cite{LLX} to our surface measures,
we multiply the representing measure in \cite[Theorem~3.3]{LLX}
by $|S^{n-1}|/|S^2|$. Theorem~\ref{t:homogeneous}
identifies this with $\|\cdot\|_K^{-(n-3)}\in\mathcal I_{n-3}$,
 so Theorem~\ref{t:bpfromaffine} gives the comparison for
three-dimensional sections. Together with earlier work, Lin, Liu and
Xiong \cite{LLX} give the following classification.

\begin{corollary}\label{c:bpclassical}
 The section inequalities \eqref{e:bpcentralassumption} imply $|K|\le|L|$
for all origin-symmetric convex bodies $K,L\subset\R^n$ if and only if
$n-k\in\{1,2,3\}$. For $4\le n-k\le n-1$ there
are symmetric convex bodies with smaller central sections
and larger volume. For $n-k=1$ the affirmative implication
holds for all symmetric star bodies by inclusion.
\end{corollary}

For two- and three-dimensional sections in $\R^n$, $n\ge4$, see
\cite[Theorem~1.1]{LLX}. To see how the two-dimensional case follows,
fix a three-dimensional subspace $E$ and apply the classical
Busemann--Petty theorem in $E$ to $K\cap E$ and $L\cap E$.
The inequalities for all two-dimensional sections in $E$ give
$|K\cap E|\le |L\cap E|$. For $n=3$ this is the desired conclusion.
For $n\ge4$ we now apply the result for three-dimensional sections.
The negative results are due to
Bourgain and Zhang \cite[Theorem~1.3]{BZ}, with the
correction of Rubin and Zhang \cite[Appendix]{RZ}; see also
\cite{Kold00}. For hyperplanes this agrees with
\cite{GKS}.

\section*{Acknowledgments} We thank Alexander Koldobsky for posing the question studied in
\cite{KRZ} and for many helpful comments and discussions.

\section*{AI Declaration} The questions studied here grew out of conversations between the
authors and Alexander Koldobsky during 2024 and 2025. During the revision, A.~Zvavitch
received free access to OpenAI's ChatGPT for
 Academic Researchers. We used ChatGPT
to help check our mathematical arguments, suggest proof strategies and to improve the
exposition. A.~Zvavitch thanks OpenAI for providing this access.
\raggedbottom

\end{document}